\documentclass[11pt]{article}
\usepackage[utf8]{inputenc}
\usepackage[T1]{fontenc}
\usepackage{lmodern}
\usepackage[margin=1.1in]{geometry}
\usepackage{amsmath,amssymb,amsthm}
\usepackage{booktabs}
\usepackage{graphicx}
\usepackage{authblk}
\usepackage[numbers]{natbib}
\usepackage{enumitem}
\usepackage{bm}
\usepackage{hyperref}
\usepackage{orcidlink}
\usepackage{tikz}
\usetikzlibrary{calc}

\definecolor{dirA}{HTML}{D62728}
\definecolor{dirB}{HTML}{1F77B4}
\definecolor{dirC}{HTML}{2CA02C}
\definecolor{dirD}{HTML}{FF7F0E}
\definecolor{dirE}{HTML}{9467BD}

\setlist[itemize]{nolistsep}

\makeatletter
\renewenvironment{proof}[1][\proofname]{\par
  \pushQED{\qed}%
  \normalfont \topsep6\p@\@plus6\p@\relax
  \trivlist
  \item[\hskip\labelsep\bfseries #1\@addpunct{.}]\ignorespaces
}{%
  \popQED\endtrivlist\@endpefalse
}
\makeatother

\newtheorem{theorem}{Theorem}
\newtheorem{lemma}[theorem]{Lemma}

\newtheorem{conjecture}[theorem]{Conjecture}
\newtheorem{corollary}[theorem]{Corollary}
\newtheorem{definition}[theorem]{Definition}
\newtheorem{remark}[theorem]{Remark}

\title{\textbf{Altitude of Hypercubes: A Counterexample to the Conjecture and an Improved Upper Bound}\thanks{This research was supported by JST ASPIRE grant JPMJAP2302.}}
\author[1]{\small\textbf{Shashanka~Kulamarva}\orcidlink{0009-0002-2982-6044}}
\affil[1]{\footnotesize Graduate School of Informatics, Kyoto University, Kyoto, Japan}
\affil[ ]{Email: \textit{kulamarva.shashanka.3k@kyoto-u.ac.jp; shashank.klm@gmail.com}\vspace{-2.5em}}
\date{}

\begin{document}
\maketitle

\begin{abstract}
    \noindent An edge-ordering of a graph $G= (V,E)$ is a bijection $\sigma\colon E\to\{1,\dots,|E|\}$. The \emph{altitude} of a graph $G$, denoted $f(G)$, is the largest $k$ such that every edge-ordering of $G$ contains a path with $k$ edges along which the labels increase. For the $d$-dimensional hypercube $Q_d$, it is known that $d/\log d \le f(Q_d)\le d$; the equality $f(Q_d)=d$ has long been conjectured, and the smallest undecided case, $Q_4$, appears as an open problem of Milans and West. We show that $f(Q_4)=3$ by exhibiting an explicit edge ordering of $Q_4$ with no increasing path of $4$ edges, and by proving a matching lower bound with an elementary argument on increasing trails. We then prove that for a Cartesian product of $G$ and $H$, $f(G\mathbin{\square}H)\le f(G)+f(H)$, and deduce that $f(Q_d)\le\lceil 3d/4\rceil$ for every $d$, and, together with a further elementary lower bound, $f(Q_5)=4$. The conjecture therefore fails for every $d\ge 4$, with a gap that grows linearly in $d$. The true order of magnitude of $f(Q_d)$ between $d/\log d$ and $3d/4$ remains open.\\
    
    \noindent\textbf{Keywords:} Altitude, edge-ordered graph, increasing path, hypercube, Cartesian product\\
    
    \noindent\textbf{Mathematics Subject Classifications:} 05C38, 05C78, 05C35, 05C76
\end{abstract}

\section{Introduction}\label{sec:intro}

Let $G$ be a finite simple graph and let $\sigma\colon E(G)\to\{1,\dots,|E(G)|\}$ be a bijection, which we call an \emph{ordering} of the edges. A \emph{path} in $G$ is a sequence of distinct vertices in which consecutive vertices are adjacent; its \emph{length} is its number of edges. A path is \emph{increasing} (with respect to $\sigma$) if the labels $\sigma(e)$ of its edges, read from one end to the other, strictly increase. The \emph{altitude} $f(G)$ is the largest integer $k$ such that every ordering of $E(G)$ admits an increasing path of length $k$; equivalently, $f(G)=\min_\sigma \ell(G,\sigma)$, where $\ell(G,\sigma)$ is the maximum length of an increasing path. For a graph without edges, $f(G)=0$.

An ordering of the edges of a graph can be treated as a schedule of pairwise contacts with distinct times. An increasing path is then a chain of contacts along which information, or an infection, can travel without revisiting a vertex; this is the setting of time-respecting paths in temporal networks~\cite{KKK00,KKK}. The altitude $f(G)$ is the length of the longest such chain that every schedule is forced to contain. If vertices may be revisited, one obtains the trail version of the problem, studied in~\cite{GK73}.

The parameter was introduced by Chv\'atal and Koml\'os~\cite{CK71}, who asked for its value on the complete graph $K_n$. Graham and Kleitman~\cite{GK73} proved that
\[
    \tfrac{1}{2}(\sqrt{4n-3}-1)<f(K_n)<\tfrac{3}{4}n.
\] 
The upper bound was lowered to $\tfrac{7}{12}n$ by Alspach, Heinrich and Graham (see~\cite{CCS84}) and then to $(\tfrac{1}{2}+o(1))n$ by Calderbank, Chung and Sturtevant~\cite{CCS84}, who related increasing paths in suitably labelled complete graphs to sequences of vectors over $\mathrm{GF}(2)$ with nonzero consecutive block sums. The lower bound was first improved by Milans~\cite{Mil} and then by Buci\'c, Kwan, Pokrovskiy, Sudakov, Tran and Wagner~\cite{BKPSTW} to $n^{1-o(1)}$. Martinsson~\cite{Mar} studied typical orderings of $K_n$.

In this paper, we study the altitude of the hypercube $Q_d$. To the best of our knowledge, the question originates from a problem of Milans and West on West's research-problem webpage~\cite{West}. The equality below has been stated as a conjecture in~\cite{DMPRT}.

\begin{conjecture}[\cite{DMPRT}; cf.~\cite{West}]
    For a $d$-dimensional hypercube $Q_d$, $f(Q_d)=d$.
\end{conjecture}

Ordering the edges by the color classes of a proper edge-coloring shows that $f(G)\le\chi'(G)$ in general (see Lemma~\ref{lem:chi}), where $\chi'(G)$ is the edge-chromatic number of $G$. In particular, coloring each edge of $Q_d$ by its direction gives $f(Q_d)\le d$ (see~\cite{DMPRT}). As a step towards this conjecture, De Silva, Molla, Pfender, Retter and Tait~\cite{DMPRT} proved a lower bound as follows.

\begin{theorem}[\cite{DMPRT}]
    For a $d$-dimensional hypercube $Q_d$ with $d \ge 2$, $f(Q_d)\ge \lceil \tfrac{d}{\log d} \rceil$ ($\log$ is the binary logarithm).
\end{theorem}

This is, to our knowledge, the best known lower bound. Note that to prove $d$ as a lower bound, we need an argument that an increasing path of length~$d$ is always possible irrespective of the edge-ordering. In~\cite{West}, it was observed that $f(Q_3)=3$ while it is not known whether $Q_4$ guarantees an increasing path of length~$4$. Hence, before this work, the conjecture was open for all $d\ge4$.

\subsection{Our results}\label{subsec:results}

We show that the conjectured equality is false from dimension four onwards, and that the failure propagates to all larger dimensions. The first result settles the smallest cases.

\begin{theorem}\label{thm:main}
    Let $Q_d$ denote the $d$-dimensional hypercube. Then
    \begin{enumerate}[label=(\alph*),nolistsep]
        \item $f(Q_d)=d$ for $1 \le d \le 3$,
        \item $f(Q_4)=3$.
    \end{enumerate}
\end{theorem}

Part (a) shows that the conjecture holds up to dimension three, in agreement with the observation in~\cite{West}. Part (b) is the first counterexample and answers the question left open there for $Q_4$. In the language of schedules, it says that although every vertex of $Q_4$ has four neighbors, the $32$ contacts can be scheduled so that no chain of contacts without repeated vertices has more than three hops.

A single counterexample in dimension $4$ says nothing by itself about $d\ge 5$. What lets the failure propagate is that altitude is subadditive under Cartesian products.

\begin{theorem}\label{thm:prod}
    For all graphs $G$ and $H$, $f(G\mathbin{\square}H)\le f(G)+f(H)$, where $\square$ denotes the Cartesian product.
\end{theorem}

Since $Q_{m+n}\cong Q_m\mathbin{\square}Q_n$ (see Lemma~\ref{lem:cube} in Section~\ref{sec:prod}), Theorem~\ref{thm:prod} lets us assemble orderings of high-dimensional cubes from the ordering of $Q_4$ in Theorem~\ref{thm:main}(b), one block of four dimensions at a time, each block saving one edge compared with the trivial bound $f(Q_d)\le d$. This gives the following bound for every dimension.

\begin{theorem}\label{thm:altBound}
    For every $d\ge 1$, $f(Q_d)\le\lceil \tfrac{3d}{4}\rceil$; equivalently, if $d=4k+r$ with $0\le r\le 3$, then $f(Q_d)\le 3k+r$. In particular $f(Q_d)<d$ for every $d\ge 4$. Moreover, $f(Q_5)=4$.
\end{theorem}

Table~\ref{tab:values} summarizes the resulting status of $f(Q_d)$. Note that $\lceil \tfrac{d}{\log d} \rceil \le 4$ when $d \le 16$.

\begin{table}[!ht]
    \centering\small
    \begin{tabular}{@{}c|ccccccc@{}}
        \toprule
        $d$ & $1$ & $2$ & $3$ & $4$ & $5$ & $6 \le d \le 16$ & $\ge 17$ \\
        \midrule
        $f(Q_d)$ & $1$ & $2$ & $3$ & $3$ & $4$ & $4 \le f(Q_d)\le\lceil \tfrac{3d}{4}\rceil$ & $\lceil \tfrac{d}{\log d} \rceil \le f(Q_d)\le\lceil \tfrac{3d}{4}\rceil$ \\
        \bottomrule
    \end{tabular}
    \caption{Status of $f(Q_d)$ after our work. For $d=6$ this leaves $f(Q_6)\in\{4,5\}$.}
    \label{tab:values}
\end{table}

Part (a) of Theorem~\ref{thm:main} is proved in Section~\ref{sec:prelim}, and Part (b) of Theorem~\ref{thm:main} is proved in Section~\ref{sec:q4} by exhibiting an explicit ordering of $E(Q_4)$ (Figure~\ref{fig:q4}) with no increasing path of $4$ edges, together with a matching lower bound that rests on an elementary argument about increasing \emph{trails}. Theorem~\ref{thm:prod} and Theorem~\ref{thm:altBound} are proved in Section~\ref{sec:prod}; the equality $f(Q_5)=4$ combines the product inequality with a short lower-bound argument from Section~\ref{sec:prelim}. The property that defines the ordering of $Q_4$ is certified by a finite case check small enough to be carried out by hand, and it was also confirmed by independent programs (Section~\ref{sec:comp}).

\section{Preliminaries}\label{sec:prelim}

We consider only finite, simple, and undirected graphs. For any basic graph-theoretic definitions and notations, refer to~\cite{WestIGT}. Two edges are \emph{adjacent} if they share an endpoint. A set of edges is called a \emph{matching} if no two edges in the set are adjacent. A matching is \emph{perfect} if it has exactly $\tfrac{|V(G)|}{2}$ edges. The \emph{Cartesian product} of two graphs $G$ and $H$, denoted $G\mathbin{\square}H$, is the graph with the vertex set $V(G)\times V(H)$, such that $(g,h)$ is adjacent to $(g',h')$ if and only if either $g=g'$ and $hh'\in E(H)$, or $h=h'$ and $gg'\in E(G)$.

For $n\ge 0$, we write $Q_n$ for the $n$-dimensional \emph{hypercube}, with $Q_0=K_1$. The hypercube $Q_d$ has vertex set $\{0,1\}^d$, two vertices being adjacent when they differ in exactly one coordinate; that coordinate is the \emph{direction} of that edge. $Q_d$ is bipartite and $d$-regular. One can see that coloring each edge by its direction is a proper edge-coloring with $d$ colors, so $\chi'(Q_d)=d$. 

First, we prove that altitude is a monotone property on graphs. 

\begin{lemma}\label{lem:mono}
    For a subgraph $H$ of $G$, $f(H)\le f(G)$. In particular, $f(Q_{d-1})\le f(Q_d)$ for $d\ge 2$.
\end{lemma}

\begin{proof}
    Let $\sigma$ be an ordering of $E(G)$ whose longest increasing path has $f(G)$ edges. Restricting $\sigma$ to $E(H)$ gives an ordering of $E(H)$. Every increasing path of this restricted ordering is an increasing path of $\sigma$ in $G$, so it has at most $f(G)$ edges. By the definition of $f(H)$ as a minimum over orderings, $f(H)\le f(G)$. Finally, since $Q_{d-1}$ is a subgraph of $Q_d$, $f(Q_{d-1})\le f(Q_d)$.
\end{proof}

A \emph{weak ordering} of $G$ is a map $\rho\colon E(G)\to\mathbb{N}$. It is \emph{proper} if adjacent edges receive different values. An ordering $\sigma$ \emph{refines} $\rho$ if $\rho(e)<\rho(e')$ implies $\sigma(e)<\sigma(e')$. An \emph{increasing trail} (with respect to an ordering $\sigma$) is a walk $v_0v_1\cdots v_k$ whose edges $e_t=v_{t-1}v_t$ satisfy $\sigma(e_1)<\dots<\sigma(e_k)$; the edges are then distinct, but vertices may repeat. An increasing path is an increasing trail with distinct vertices. Now, we have a lemma on weak orderings.

\begin{lemma}\label{lem:weak}
    Let $\rho$ be a proper weak ordering of $G$ and let $\sigma$ refine $\rho$. A path is increasing for $\sigma$ if and only if $\rho$ strictly increases along it. Consequently, all refinements of $\rho$ have the same increasing paths, and if $\rho$ strictly increases along no path of length $k$, then $f(G)\le k-1$.
\end{lemma}

\begin{proof}
    The consecutive edges of a path are adjacent, so they have distinct $\rho$-values, and for such a pair $\sigma(e)<\sigma(e')$ holds exactly when $\rho(e)<\rho(e')$ since $\sigma$ refines $\rho$.
\end{proof}

Now, take a proper edge-coloring of $G$ with $\chi'(G)$ colors as a proper weak ordering of $G$. Since colors strictly increase along an increasing path, its length is at most $\chi'(G)$ by Lemma~\ref{lem:weak}. Thus, we have the following lemma.

\begin{lemma}\label{lem:chi}
    $f(G)\le\chi'(G)$. In particular $f(Q_d)\le d$.
\end{lemma}

We now present a couple of lemmas necessary to prove our results.

\begin{lemma}\label{lem:trail}
    Every ordering of $G$ admits an increasing trail with at least $\tfrac{2|E(G)|}{|V(G)|}$ edges. In particular, every ordering of a $d$-regular graph admits an increasing trail with at least $d$ edges.
\end{lemma}

\begin{proof}
    Process the edges in increasing order, maintaining for each vertex $v$ an increasing trail $T_v$ ending at $v$ and consisting of processed edges, with $c(v)$ edges; initially every $T_v$ is trivial and $c(v)=0$. When $e=uv$ is processed, replace $T_u$ by $T_v$ followed by $e$ and, simultaneously, $T_v$ by the old $T_u$ followed by $e$. Both new trails are increasing, because every previously processed edge precedes $e$. Hence $(c(u),c(v))$ becomes $(c(v)+1,\,c(u)+1)$, and $\sum_v c(v)$ grows by exactly $2$ with each edge. At the end $\sum_v c(v)=2|E(G)|$, so some $c(v)\ge \tfrac{2|E(G)|}{|V(G)|}$.
\end{proof}

\begin{lemma}\label{lem:window}
    Let $v_0v_1\cdots v_k$ be an increasing trail in a bipartite graph and suppose $v_a=v_b$ with $a<b$. Then $b-a\ge 4$. Consequently, any three consecutive edges of an increasing trail form a path, and four consecutive edges $e_{s+1},\dots,e_{s+4}$ form a path unless $v_s=v_{s+4}$.
\end{lemma}

\begin{proof}
    Clearly $b-a\ne 1$. If $b-a=2$, then $e_{a+1}=e_{a+2}$, contradicting strict monotonicity. A closed walk in a bipartite graph has even length, so $b-a$ is even and hence at least $4$.
\end{proof}

Now, we are ready to prove our results. First, we prove part (a) of Theorem~\ref{thm:main}.

\begin{proof}[Proof of Theorem~\ref{thm:main}(a)]
    The upper bounds follow from Lemma~\ref{lem:chi}. By Lemma~\ref{lem:trail}, every ordering of $Q_d$ has an increasing trail with at least $d$ edges; for $d\le 3$, its first $d$ edges form a path by Lemma~\ref{lem:window}, implying the lower bounds, as desired.
\end{proof}

Next, we provide a lower bound for the altitude of $Q_d$ for $d\ge 5$.

\begin{lemma}\label{lem:lowfour}
    $f(Q_d)\ge 4$ for every $d\ge 5$.
\end{lemma}

\begin{proof}
    Let $\sigma$ be an ordering of $Q_d$ with $d\ge5$. By Lemma~\ref{lem:trail} there is an increasing trail whose first five edges $e_1<\dots<e_5$ form a trail $v_0v_1\cdots v_5$. By Lemma~\ref{lem:window}, the window $e_1,\dots,e_4$ is a path unless $v_0=v_4$, and the window $e_2,\dots,e_5$ is a path unless $v_1=v_5$. If neither were a path, then $v_0=v_4$ and $v_1=v_5$, whence $e_5=v_4v_5=v_0v_1=e_1$, contradicting $\sigma(e_1)<\sigma(e_5)$. So one of the two windows is an increasing path with four edges.
\end{proof}

\section{The case \texorpdfstring{$\bm{d=4}$}{d=4}}\label{sec:q4}

We now exhibit an ordering of $Q_4$ with no increasing path of length $4$. The ordering belongs to a family that we describe for general $d$.

\begin{definition}[Class orderings]\label{def:family}
    Let $d\ge 2$ and let $\{1,2,\dots,d\}=A\cup B$ for non-empty sets $A$ and $B$ with $A\cap B=\emptyset$. For a vertex $x=(x_1,\dots,x_d)$ put $\alpha(x)=\sum_{i\in A}x_i \bmod 2$ and $\beta(x)=\sum_{i\in B}x_i\bmod 2$, and call $s(x)=(\alpha(x),\beta(x))$ the \emph{state} of $x$. An edge $e$ of direction $i$ has \emph{class} $\kappa(e)=(i,\varepsilon)$, where $\varepsilon=\beta(x)$ if $i\in A$ and $\varepsilon=\alpha(x)$ if $i\in B$, for either endpoint $x$ of $e$; this is well-defined because flipping a coordinate in $A$ does not change $\beta$, and flipping a coordinate in $B$ does not change $\alpha$. There are $2d$ classes. Given a linear order $\prec$ on the classes, let $\rho_\prec(e)$ be the rank of $\kappa(e)$. Any ordering of $E(Q_d)$ refining $\rho_\prec$ is denoted $O(A,B,\prec)$.
\end{definition}

First, we have a lemma on the structure of these classes.

\begin{lemma}\label{lem:class}
    Let $A$ and $B$ be as in Definition~\ref{def:family}. Then
    \begin{enumerate}[label=(\alph*),nolistsep]
        \item Two distinct edges of the same class are non-adjacent; hence $\rho_\prec$ is proper, and by Lemma~\ref{lem:weak}, all orderings $O(A,B,\prec)$ have the same increasing paths.
        \item An edge of class $(i,\varepsilon)$ joins vertices of states $(0,\varepsilon)$ and $(1,\varepsilon)$ if $i\in A$, and of states $(\varepsilon,0)$ and $(\varepsilon,1)$ if $i\in B$.
    \end{enumerate}
\end{lemma}

\begin{proof}
    (a). Edges of the same class have the same direction, and the edges of a fixed direction form a perfect matching. Adjacent edges therefore lie in different classes.
    
    \noindent (b). Flipping a coordinate in $A$ changes $\alpha$ and keeps $\beta=\varepsilon$; flipping a coordinate in $B$ changes $\beta$ and keeps $\alpha=\varepsilon$. Hence, the claim.
\end{proof}

Write $W=(0,0)$, $X=(1,0)$, $Y=(1,1)$, $Z=(0,1)$ for the four states. By Lemma~\ref{lem:class}(b), the classes $(i,0)$ with $i\in A$ join $W$ and $X$; those $(i,1)$ with $i\in A$ join $Z$ and $Y$; those $(i,0)$ with $i\in B$ join $W$ and $Z$; and those $(i,1)$ with $i\in B$ join $X$ and $Y$. Thus states and classes form a $4$-cycle $W X Y Z$ in which every side carries several classes.

We now have some necessary conditions for an increasing path of $O(A,B,\prec)$.

\begin{lemma}\label{lem:nec}
    Let $v_0v_1\cdots v_k$ be an increasing trail of $O(A,B,\prec)$. For $1\le t\le k$, let $i_t$ and $c_t$ denote the direction and the class of the edge $v_{t-1}v_t$. Then
    \begin{enumerate}[label=(\roman*),nolistsep]
        \item $c_1\prec c_2\prec \dots\prec c_k$, and $c_t$ joins the states $s(v_{t-1})$ and $s(v_t)$ for each $t$,
        \item if the trail is a path, there are no $0\le a<b\le k$ such that every direction occurs an even number of times among $i_{a+1},\dots,i_b$.
    \end{enumerate}
\end{lemma}

\begin{proof}
    (i) Since $O(A,B,\prec)$ refines $\rho_\prec$, the ranks of the classes along an increasing path do not decrease. Consecutive edges of a trail are adjacent, so by Lemma~\ref{lem:class}(a) they lie in different classes, implying $c_1\prec\dots\prec c_k$. The second assertion is Lemma~\ref{lem:class}(b), applied to the edge $v_{t-1}v_t$.

    (ii) Suppose $a<b$ and every direction occurs an even number of times among $i_{a+1},\dots,i_b$. The vertex $v_b$ is obtained from $v_a$ by flipping the coordinates $i_{a+1},\dots,i_b$, and each coordinate is flipped an even number of times, so $v_b=v_a$. This contradicts the fact that the vertices of a path are distinct.
\end{proof}

In particular, the state $s(v_t)$ is an endpoint state of both $c_t$ and $c_{t+1}$, and $c_{t+1}$ is traversed away from it along the increasing path; this is what Table~\ref{tab:q4} encodes for $Q_4$.

\begin{theorem}[Restatement of Theorem~\ref{thm:main}(b)]\label{thm:q4}
    $f(Q_4)=3$. More precisely, let $A=\{1,3\}$, $B=\{2,4\}$ and order the classes by
    \[
        (3,0)\prec(1,1)\prec(2,1)\prec(4,0)\prec(1,0)\prec(3,1)\prec(2,0)\prec(4,1).
    \]
    Then $O(A,B,\prec)$ has no increasing path with four edges (see Appendix~\ref{app:edges} for an explicit ordering).
\end{theorem}

\begin{proof}
    \textbf{\textit{Lower bound:}} By Lemma~\ref{lem:mono} and Theorem~\ref{thm:main}(a), we have $f(Q_4) \ge f(Q_3) = 3$.

    \noindent\textbf{\textit{Upper bound:}} Number the classes $1,\dots,8$ in the order $\prec$ displayed above. Table~\ref{tab:q4} lists, for each class, its direction, the two states it joins, and the classes of larger rank that can follow it in each of its two traversals. Suppose an increasing path $v_0\cdots v_4$ exists, with class ranks $r_1<r_2<r_3<r_4$. Each class joins two distinct states, so by Lemma~\ref{lem:nec}(i), the successor of a class is determined by the state just reached; Table~\ref{tab:q4} lists these successors. Since $r_4\le 8$, we have $r_1\le 5$. Moreover, if $r_1=5$ then $r_2\in\{7,8\}$, and these classes have no successors, so $r_3$ would not exist; hence $r_1\le 4$. The admissible rank sequences are then found based on the value of $r_1$ as follows:
    \begin{itemize}
        \item $r_1=1$: $1\to3\to6\to7$ and $1\to4\to6\to8$ (all other branches stop after three classes);
        \item $r_1=2$: $2\to3\to5\to7$ and $2\to4\to5\to8$;
        \item $r_1\in\{3,4\}$: every branch stops after three classes.
    \end{itemize}
    Their directions are $(3,2,3,2)$, $(3,4,3,4)$, $(1,2,1,2)$ and $(1,4,1,4)$. In each, every direction occurs an even number of times, so Lemma~\ref{lem:nec}(ii) fails. Hence no increasing path with four edges exists, and $f(Q_4)\le 3$.
\end{proof}

\begin{table}[!ht]
    \centering\small
    \begin{tabular}{rcccp{7.2cm}}
        \toprule
        Rank & Class & Dir. & Joins & Successors \\
        \midrule
        1 & $(3,0)$ & $3$ & $WX$ & $W\to X$: 3, 5, 8; $X\to W$: 4, 5, 7 \\
        2 & $(1,1)$ & $1$ & $ZY$ & $Z\to Y$: 3, 6, 8; $Y\to Z$: 4, 6, 7 \\
        3 & $(2,1)$ & $2$ & $XY$ & $X\to Y$: 6, 8; $Y\to X$: 5, 8 \\
        4 & $(4,0)$ & $4$ & $WZ$ & $W\to Z$: 6, 7; $Z\to W$: 5, 7 \\
        5 & $(1,0)$ & $1$ & $WX$ & $W\to X$: 8; $X\to W$: 7 \\
        6 & $(3,1)$ & $3$ & $ZY$ & $Z\to Y$: 8; $Y\to Z$: 7 \\
        7 & $(2,0)$ & $2$ & $WZ$ & $W\to Z$: none; $Z\to W$: none \\
        8 & $(4,1)$ & $4$ & $XY$ & $X\to Y$: none; $Y\to X$: none \\
        \bottomrule
    \end{tabular}
    \caption{Classes of the ordering of $Q_4$. A row gives the rank, the class $(i,\varepsilon)$, the direction $i$, and the two states joined. The last column lists, for each of the two traversals $s\to s'$ of the class, the ranks of the classes of larger rank that contain the state $s'$ reached; these are the classes that can follow it in an increasing path.}
    \label{tab:q4}
\end{table}

\begin{figure}[!ht]
    \centering
    \resizebox{1\textwidth}{!}{%
    \begin{tikzpicture}[x=1in,y=1in,
      edge/.style={line width=0.8pt,line cap=round},
      el/.style={fill=white,line width=0.4pt,inner sep=1.2pt,font=\fontsize{9.5}{10.5}\selectfont},
      vtx/.style={circle,fill=black,text=white,inner sep=0.5pt,minimum size=12.5pt,font=\fontsize{8}{9}\selectfont}]
        \useasboundingbox (-3.15,-3.06) rectangle (3.15,2.74);
        \draw[edge,dirC,dashed] (-2.924,-0.992) -- (-0.985,-2.6);
        \draw[edge,dirC,dashed] (0.337,-0.992) -- (2.276,-2.6);
        \draw[edge,dirC,dashed] (-2.276,2.6) -- (-0.337,0.992);
        \draw[edge,dirC,dashed] (0.985,2.6) -- (2.924,0.992);
        \draw[edge,dirA] (-2.924,2.219) -- (0.337,2.219);
        \draw[edge,dirA] (-0.985,0.61) -- (2.276,0.61);
        \draw[edge,dirA] (-2.276,-0.61) -- (0.985,-0.61);
        \draw[edge,dirA] (-0.337,-2.219) -- (2.924,-2.219);
        \draw[edge,dirB,dash dot] (0.337,-0.992) -- (0.337,2.219);
        \draw[edge,dirB,dash dot] (-0.985,-2.6) -- (-0.985,0.61);
        \draw[edge,dirB,dash dot] (0.985,-0.61) -- (0.985,2.6);
        \draw[edge,dirB,dash dot] (-0.337,-2.219) -- (-0.337,0.992);
        \draw[edge,dirD,dotted] (-2.924,-0.992) -- (-2.276,-0.61);
        \draw[edge,dirD,dotted] (-2.924,2.219) -- (-2.276,2.6);
        \draw[edge,dirD,dotted] (2.276,-2.6) -- (2.924,-2.219);
        \draw[edge,dirD,dotted] (2.276,0.61) -- (2.924,0.992);
        \draw[edge,dirA] (-2.924,-0.992) -- (0.337,-0.992);
        \draw[edge,dirA] (-0.985,-2.6) -- (2.276,-2.6);
        \draw[edge,dirA] (-2.276,2.6) -- (0.985,2.6);
        \draw[edge,dirA] (-0.337,0.992) -- (2.924,0.992);
        \draw[edge,dirC,dashed] (-2.924,2.219) -- (-0.985,0.61);
        \draw[edge,dirC,dashed] (0.337,2.219) -- (2.276,0.61);
        \draw[edge,dirC,dashed] (-2.276,-0.61) -- (-0.337,-2.219);
        \draw[edge,dirC,dashed] (0.985,-0.61) -- (2.924,-2.219);
        \draw[edge,dirB,dash dot] (-2.924,-0.992) -- (-2.924,2.219);
        \draw[edge,dirB,dash dot] (2.276,-2.6) -- (2.276,0.61);
        \draw[edge,dirB,dash dot] (-2.276,-0.61) -- (-2.276,2.6);
        \draw[edge,dirB,dash dot] (2.924,-2.219) -- (2.924,0.992);
        \draw[edge,dirD,dotted] (0.337,-0.992) -- (0.985,-0.61);
        \draw[edge,dirD,dotted] (0.337,2.219) -- (0.985,2.6);
        \draw[edge,dirD,dotted] (-0.985,-2.6) -- (-0.337,-2.219);
        \draw[edge,dirD,dotted] (-0.985,0.61) -- (-0.337,0.992);
        \node[el,draw=dirC] at (-1.994,-1.764) {1};
        \node[el,draw=dirC] at (1.268,-1.764) {2};
        \node[el,draw=dirC] at (-1.345,1.828) {3};
        \node[el,draw=dirC] at (1.916,1.828) {4};
        \node[el,draw=dirA] at (-1.359,2.219) {5};
        \node[el,draw=dirA] at (0.58,0.61) {6};
        \node[el,draw=dirA] at (-0.71,-0.61) {7};
        \node[el,draw=dirA] at (1.228,-2.219) {8};
        \node[el,draw=dirB] at (0.337,0.421) {9};
        \node[el,draw=dirB] at (-0.985,-1.187) {10};
        \node[el,draw=dirB] at (0.985,1.316) {11};
        \node[el,draw=dirB] at (-0.337,-0.806) {12};
        \node[el,draw=dirD] at (-2.613,-0.809) {13};
        \node[el,draw=dirD] at (-2.613,2.402) {14};
        \node[el,draw=dirD] at (2.587,-2.417) {15};
        \node[el,draw=dirD] at (2.587,0.793) {16};
        \node[el,draw=dirA] at (-1.359,-0.992) {17};
        \node[el,draw=dirA] at (0.58,-2.6) {18};
        \node[el,draw=dirA] at (-0.71,2.6) {19};
        \node[el,draw=dirA] at (1.228,0.992) {20};
        \node[el,draw=dirC] at (-1.994,1.447) {21};
        \node[el,draw=dirC] at (1.268,1.447) {22};
        \node[el,draw=dirC] at (-1.345,-1.382) {23};
        \node[el,draw=dirC] at (1.916,-1.382) {24};
        \node[el,draw=dirB] at (-2.924,0.549) {25};
        \node[el,draw=dirB] at (2.276,-1.059) {26};
        \node[el,draw=dirB] at (-2.276,0.931) {27};
        \node[el,draw=dirB] at (2.924,-0.678) {28};
        \node[el,draw=dirD] at (0.648,-0.809) {29};
        \node[el,draw=dirD] at (0.648,2.402) {30};
        \node[el,draw=dirD] at (-0.674,-2.417) {31};
        \node[el,draw=dirD] at (-0.674,0.793) {32};
        \node[vtx] at (-2.924,-0.992) {0};
        \node[vtx] at (0.337,-0.992) {1};
        \node[vtx] at (-2.924,2.219) {2};
        \node[vtx] at (0.337,2.219) {3};
        \node[vtx] at (-0.985,-2.6) {4};
        \node[vtx] at (2.276,-2.6) {5};
        \node[vtx] at (-0.985,0.61) {6};
        \node[vtx] at (2.276,0.61) {7};
        \node[vtx] at (-2.276,-0.61) {8};
        \node[vtx] at (0.985,-0.61) {9};
        \node[vtx] at (-2.276,2.6) {10};
        \node[vtx] at (0.985,2.6) {11};
        \node[vtx] at (-0.337,-2.219) {12};
        \node[vtx] at (2.924,-2.219) {13};
        \node[vtx] at (-0.337,0.992) {14};
        \node[vtx] at (2.924,0.992) {15};
        \draw[edge,dirA] (-2.05,-2.94) -- ++(0.3,0) node[right,font=\small,black] {direction 1};
        \draw[edge,dirB,dash dot] (-0.87,-2.94) -- ++(0.3,0) node[right,font=\small,black] {direction 2};
        \draw[edge,dirC,dashed] (0.31,-2.94) -- ++(0.3,0) node[right,font=\small,black] {direction 3};
        \draw[edge,dirD,dotted] (1.49,-2.94) -- ++(0.3,0) node[right,font=\small,black] {direction 4};
    \end{tikzpicture}%
    }
    \caption{The ordering of $E(Q_4)$ from Theorem~\ref{thm:q4}. Vertex $x$ is labelled by the integer $\sum_i x_i2^{i-1}$, so edges of direction $i$ join vertices whose labels differ by $2^{i-1}$. Edges of directions $1,2,3,4$ are drawn \textcolor{dirA}{solid}, \textcolor{dirB}{dash-dotted}, \textcolor{dirC}{dashed} and \textcolor{dirD}{dotted}, respectively. Each edge carries its position $1,\dots,32$ in the ordering (ties inside a class are broken by the smaller endpoint).}
    \label{fig:q4}
\end{figure}
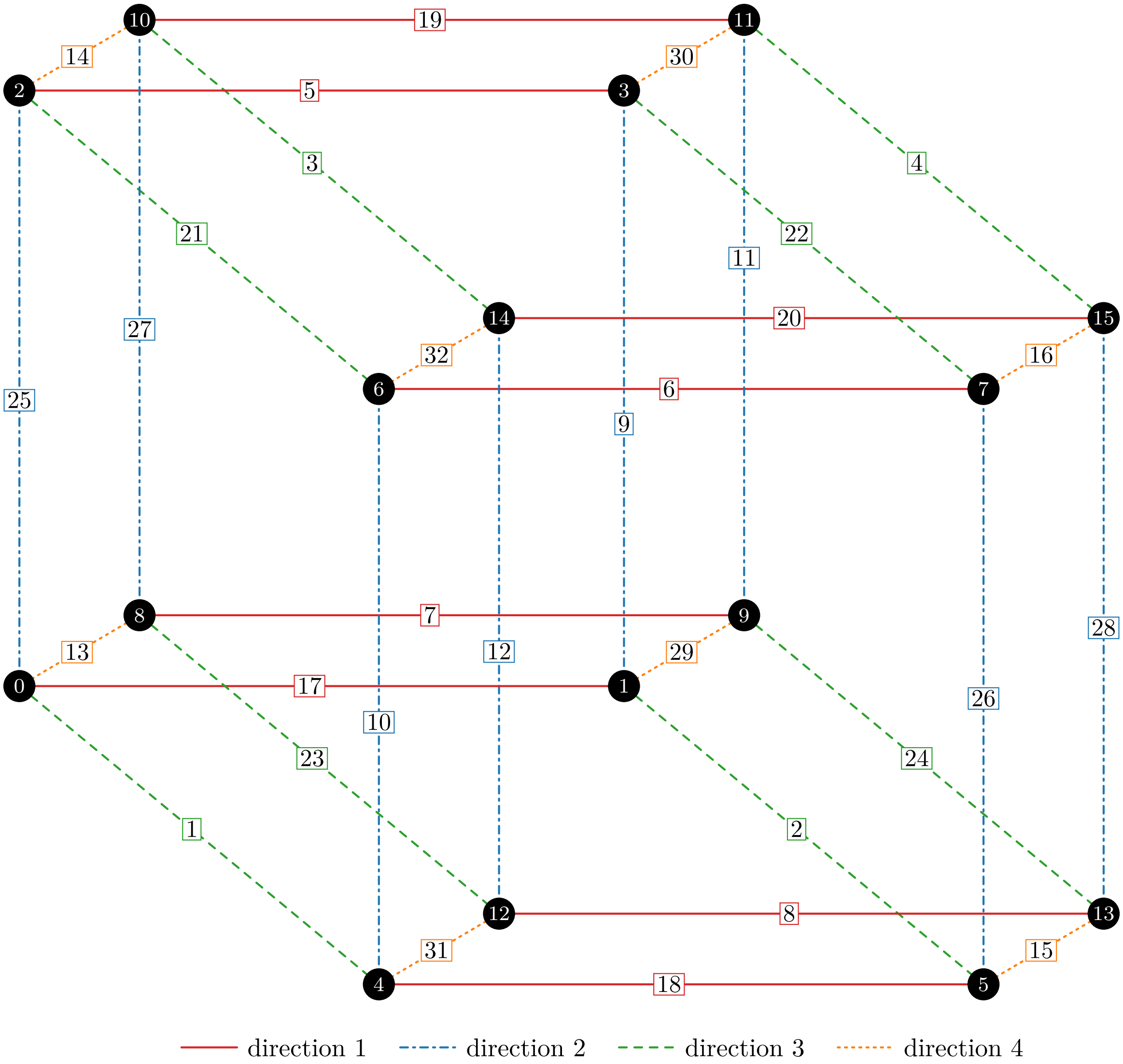

Figure~\ref{fig:q4} displays the complete ordering of Theorem~\ref{thm:q4}, with each edge labeled by its position $1,2,\dots,32$. The absence of increasing paths with four edges can also be checked directly on the figure, although this is tedious; we also confirmed it by computer (Section~\ref{sec:comp}).

\begin{remark}\label{rem:obs}
    By Lemma~\ref{lem:nec}(i), the only way to follow four increasing classes is one of the four chains above. Each alternates between two directions, so every increasing trail with four edges is a $4$-cycle (a computer check shows that there are exactly $16$ of them), never a path. The ordering does have increasing paths with three edges, namely $64$ of them (see Table~\ref{tab:count}), consistent with $f(Q_4)= 3$.
\end{remark}

\section{Higher dimensions via Cartesian products}\label{sec:prod}

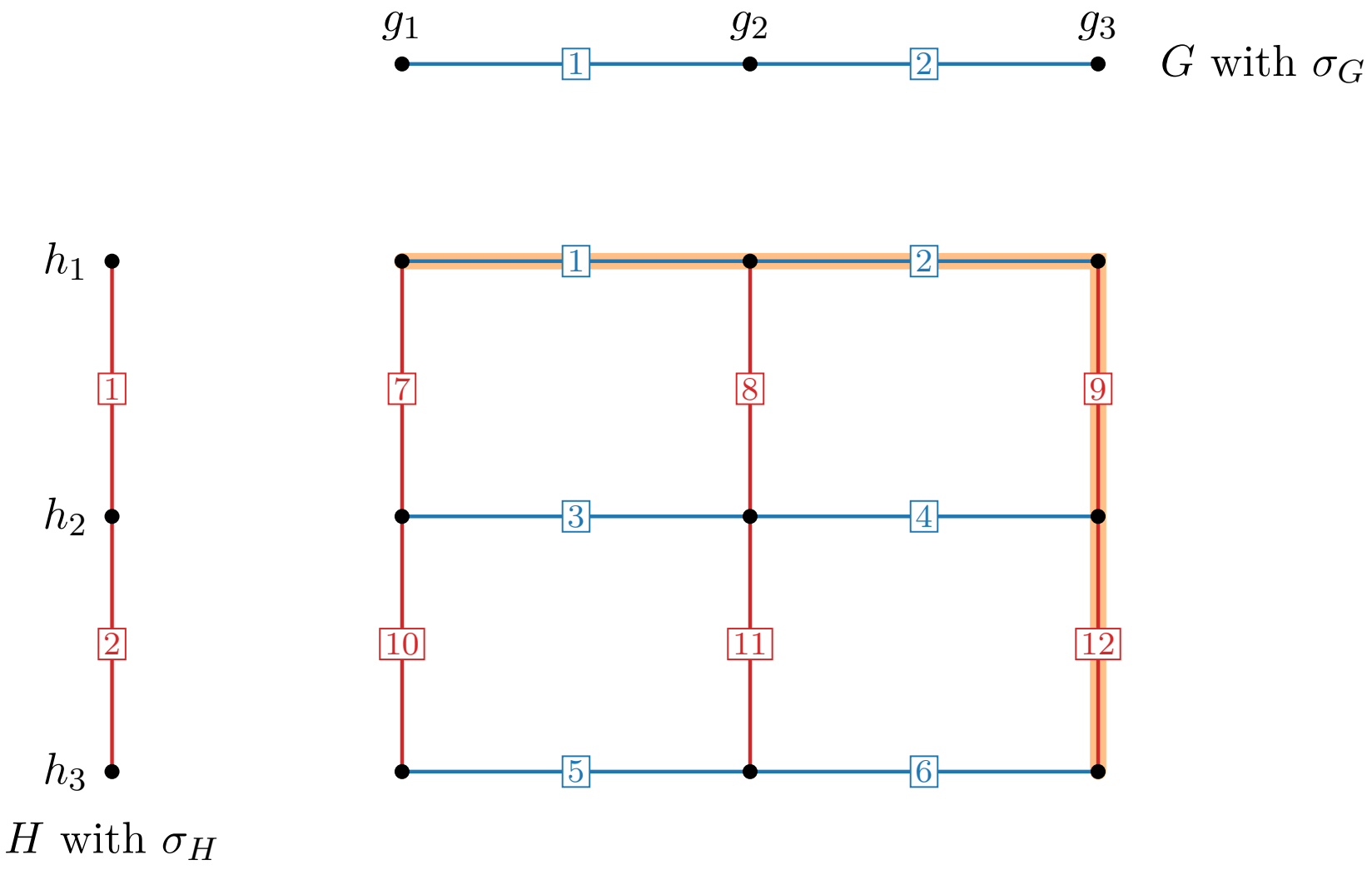
\begin{figure}[!ht]
    \centering
    \resizebox{0.72\textwidth}{!}{%
    \begin{tikzpicture}[x=1cm,y=1cm, v/.style={circle,fill=black,inner sep=1.3pt}, ge/.style={line width=0.9pt,dirB}, he/.style={line width=0.9pt,dirA}, lb/.style={fill=white,draw,line width=0.4pt,inner sep=1.2pt,font=\scriptsize}, hl/.style={line width=4pt,dirD,opacity=0.5,line cap=round}]
        \useasboundingbox (-3.3,-5.3) rectangle (9.2,2.6);
        \foreach \j in {1,2,3}{\foreach \i in {1,2,3}{
            \coordinate (p\j\i) at ({3*(\j-1)},{-2.2*(\i-1)});}}
        \draw[hl] (p11)--(p21)--(p31)--(p32)--(p33);
        \foreach \i/\a/\b in {1/1/2, 2/3/4, 3/5/6}{
            \draw[ge] (p1\i)--(p2\i) node[lb,midway]{\a};
            \draw[ge] (p2\i)--(p3\i) node[lb,midway]{\b};}
        \foreach \j/\a/\b in {1/7/10, 2/8/11, 3/9/12}{
            \draw[he] (p\j1)--(p\j2) node[lb,midway]{\a};
            \draw[he] (p\j2)--(p\j3) node[lb,midway]{\b};}
        \foreach \j in {1,2,3}{\foreach \i in {1,2,3}{\node[v] at (p\j\i) {};}}
        \foreach \j in {1,2,3}{\coordinate (g\j) at ({3*(\j-1)},1.7);}
        \draw[ge] (g1)--(g2) node[lb,midway]{1};
        \draw[ge] (g2)--(g3) node[lb,midway]{2};
        \foreach \j in {1,2,3}{\node[v,label=above:{$g_\j$}] at (g\j) {};}
        \foreach \i in {1,2,3}{\coordinate (h\i) at (-2.5,{-2.2*(\i-1)});}
        \draw[he] (h1)--(h2) node[lb,midway]{1};
        \draw[he] (h2)--(h3) node[lb,midway]{2};
        \foreach \i in {1,2,3}{\node[v,label=left:{$h_\i$}] at (h\i) {};}
        \node[right] at (6.4,1.7) {$G$ with $\sigma_G$};
        \node[below] at (-2.5,-4.7) {$H$ with $\sigma_H$};
    \end{tikzpicture}%
    }
    \caption{The product ordering for $G=H=P_3$, the path with two edges. Rows are copies of $G$, columns are copies of $H$. The three copies of $G$ receive the labels $1,\dots,6$ in turn, each following $\sigma_G$, and then the $H$-edges receive $7,\dots,12$. The highlighted increasing path has $f(G)+f(H)=4$ edges, and no increasing path can return from an $H$-edge to a $G$-edge.}
    \label{fig:ex}
\end{figure}

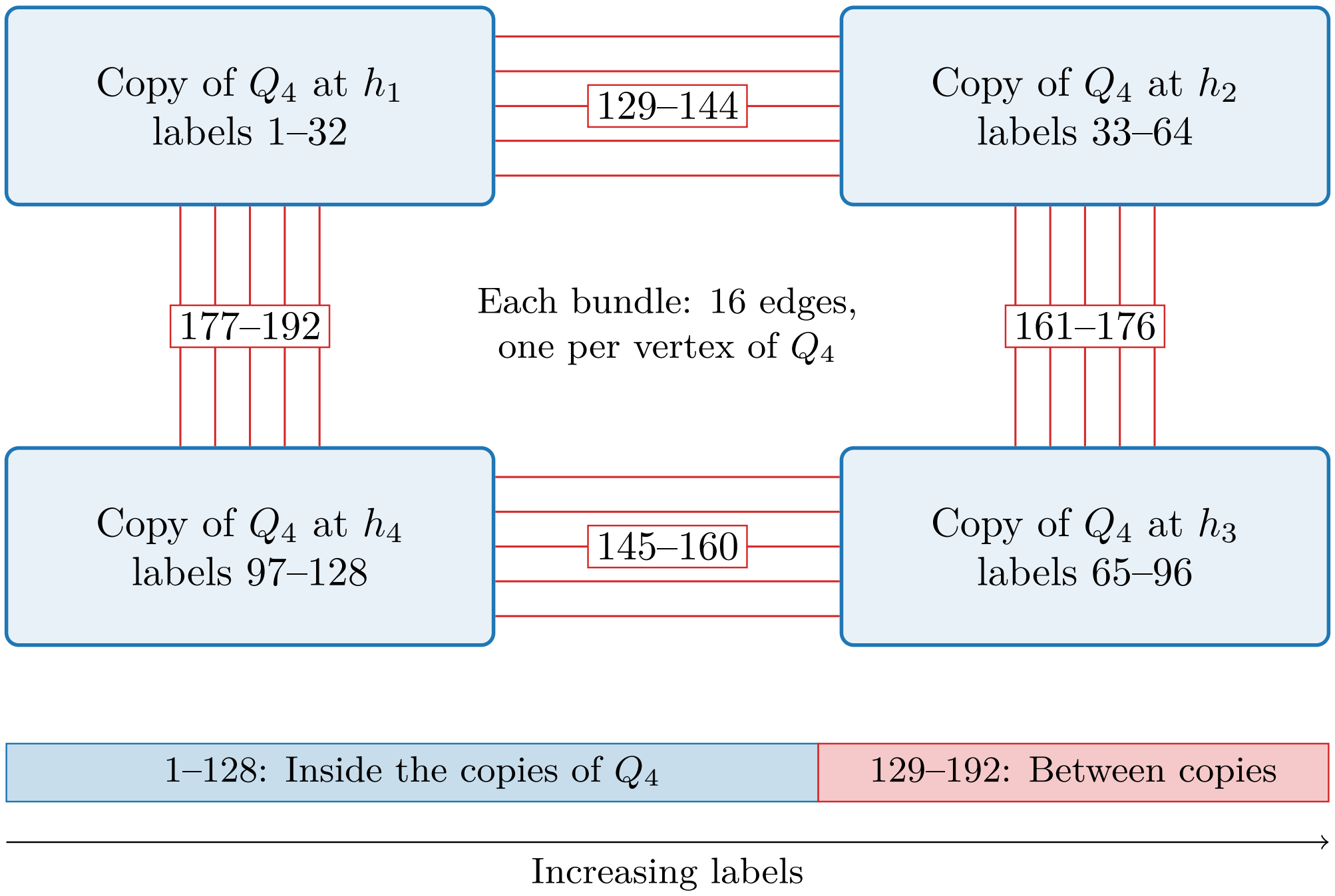
\begin{figure}[!ht]
    \centering
    \resizebox{0.85\textwidth}{!}{%
    \begin{tikzpicture}[x=1cm,y=1cm, cp/.style={draw=dirB, fill=dirB!10, line width=0.9pt, rounded corners=3pt, minimum width=4.2cm, minimum height=1.7cm, align=center, font=\small}, hb/.style={line width=0.5pt, dirA}, lb/.style={fill=white, draw=dirA, line width=0.4pt, inner sep=2pt, font=\small}]
        \useasboundingbox (-5.9,-5.2) rectangle (5.9,2.95);
        \node[cp] (c1) at (-3.6, 1.9) {Copy of $Q_4$ at $h_1$\\ labels $1$--$32$};
        \node[cp] (c2) at ( 3.6, 1.9) {Copy of $Q_4$ at $h_2$\\ labels $33$--$64$};
        \node[cp] (c3) at ( 3.6,-1.9) {Copy of $Q_4$ at $h_3$\\ labels $65$--$96$};
        \node[cp] (c4) at (-3.6,-1.9) {Copy of $Q_4$ at $h_4$\\ labels $97$--$128$};
        \foreach \d in {-0.6,-0.3,0,0.3,0.6}{
            \draw[hb] ($(c1.east)+(0,\d)$) -- ($(c2.west)+(0,\d)$);
            \draw[hb] ($(c3.west)+(0,\d)$) -- ($(c4.east)+(0,\d)$);
            \draw[hb] ($(c2.south)+(\d,0)$) -- ($(c3.north)+(\d,0)$);
            \draw[hb] ($(c4.north)+(\d,0)$) -- ($(c1.south)+(\d,0)$);}
        \node[lb] at ($(c1)!0.5!(c2)$) {$129$--$144$};
        \node[lb] at ($(c2)!0.5!(c3)$) {$161$--$176$};
        \node[lb] at ($(c3)!0.5!(c4)$) {$145$--$160$};
        \node[lb] at ($(c4)!0.5!(c1)$) {$177$--$192$};
        \node[font=\footnotesize,align=center] at (0,0) {Each bundle: $16$ edges,\\ one per vertex of $Q_4$};
        \draw[fill=dirB!25,draw=dirB] (-5.7,-4.1) rectangle (1.3,-3.6);
        \draw[fill=dirA!25,draw=dirA] (1.3,-4.1) rectangle (5.7,-3.6);
        \node[font=\footnotesize] at (-2.2,-3.85) {$1$--$128$: Inside the copies of $Q_4$};
        \node[font=\footnotesize] at (3.5,-3.85) {$129$--$192$: Between copies};
        \draw[->] (-5.7,-4.45) -- (5.7,-4.45) node[midway,below,font=\footnotesize] {Increasing labels};
    \end{tikzpicture}%
    }
    \caption{Extending orderings $\sigma$ of $Q_4$ and $\tau$ of $Q_2$ to $Q_4\mathbin{\square}Q_2$. Each box is a copy of $Q_4$, one for each vertex $h_t$ of $Q_2$; it is ordered by $\sigma$ and receives the labels $32(t-1)+1,\dots,32t$. Each bundle of $16$ parallel edges (one for each vertex of $Q_4$) is one edge of $Q_2$ and receives $128+16(\tau-1)+s$ for $s=1,\dots,16$. Here $\tau$ is $1,3,2,4$ around the cycle $h_1h_2h_3h_4$, an ordering of $Q_2$ with no increasing path of three edges.}
    \label{fig:q4q2}
\end{figure}

This section proves Theorem~\ref{thm:prod} and Theorem~\ref{thm:altBound}. To obtain an ordering of the Cartesian product $G \mathbin{\square} H$, the idea is to first label all edges that lie in copies of $G$, copy after copy, and each in the order $\sigma_G$, and only afterwards all edges that lie in copies of $H$. Figure~\ref{fig:ex} shows this on a small example, and Figure~\ref{fig:q4q2} shows how it extends given orderings of $Q_4$ and $Q_2$ to $Q_4\mathbin{\square}Q_2$.

\begin{definition}[Product ordering]\label{def:prod}
    Let $\sigma_G$ and $\sigma_H$ be orderings of $G$ and $H$. Write $V(G)=\{g_1,\dots,g_a\}$ and $V(H)=\{h_1,\dots,h_b\}$. The \emph{product ordering} $\sigma$ of $E(G\mathbin{\square}H)$ gives the edge $\{(g,h_t),(g',h_t)\}$ of the copy $G\times\{h_t\}$ the label
    \[
        (t-1)\,|E(G)|+\sigma_G(gg'),
    \]
    and gives the edge $\{(g_s,h),(g_s,h')\}$ of the copy $\{g_s\}\times H$ the label
    \[
        b\,|E(G)|+(\sigma_H(hh')-1)\,a+s.
    \]
\end{definition}

In words, the labels $1,2,\dots,b|E(G)|$ go to the edges of the copies of $G$: the copies $G\times\{h_1\},\dots,G\times\{h_b\}$ are labeled one after the other, each in the order $\sigma_G$. The remaining labels go to the edges of the copies of $H$. We go through the edges of $H$ in the order $\sigma_H$, and each edge $hh'$ of $H$ is replaced by its $a$ copies $\{(g_s,h),(g_s,h')\}$, $s=1,\dots,a$, which receive $a$ consecutive labels in the order $g_1,\dots,g_a$. Thus the labels are exactly $1,2,\dots,|E(G\mathbin{\square}H)|$, each used once, and every label of a $G$-edge is smaller than every label of an $H$-edge.

Using this product ordering, we prove Theorem~\ref{thm:prod}.

\begin{proof}[Proof of Theorem~\ref{thm:prod}]
    Let $\sigma_G$ and $\sigma_H$ be orderings with $\ell(G,\sigma_G)=f(G)$ and $\ell(H,\sigma_H)=f(H)$, and let $\sigma$ be the product ordering. Let $v_0\cdots v_k$ be an increasing path of $G\mathbin{\square}H$ for $\sigma$. Every label of a $G$-edge is smaller than every label of an $H$-edge, so for some $j$ the first $j$ edges are $G$-edges and the remaining ones are $H$-edges.

    A $G$-edge does not change the $H$-coordinate, and consecutive edges share a vertex, so $v_0,\dots,v_j$ lie in one copy $G\times\{h_t\}$. Inside this copy the label of an edge is $(t-1)|E(G)|+\sigma_G(gg')$, so $\sigma_G$ increases along the path; its vertices are distinct, so projecting to $G$ gives an increasing path for $\sigma_G$ with $j$ edges, and $j\le\ell(G,\sigma_G)=f(G)$. Likewise $v_j,\dots,v_k$ lie in one copy $\{g_s\}\times H$, where the label is $b|E(G)|+(\sigma_H(hh')-1)a+s$, so $\sigma_H$ increases along the path and $k-j\le\ell(H,\sigma_H)=f(H)$. Hence $\ell(G\mathbin{\square}H,\sigma)\le f(G)+f(H)$, and $f(G\mathbin{\square}H)\le f(G)+f(H)$.
\end{proof}

To apply Theorem~\ref{thm:prod} to hypercubes, we express a hypercube as a Cartesian product of lower-dimensional hypercubes.

\begin{lemma}\label{lem:cube}
    For all $m,n\ge 0$, $Q_{m+n}\cong Q_m\mathbin{\square}Q_n$. Consequently, $Q_{d_1+\cdots+d_s}\cong Q_{d_1}\mathbin{\square}\cdots\mathbin{\square}Q_{d_s}$ for all $d_1,\dots,d_s\ge 0$.
\end{lemma}

\begin{proof}
    Split a binary $(m+n)$-tuple $x\in\{0,1\}^{m+n}$ as $x=(x',x'')$ with $x'\in\{0,1\}^m$ and $x''\in\{0,1\}^n$. The map $x\mapsto(x',x'')$ is a bijection from $V(Q_{m+n})$ to $V(Q_m)\times V(Q_n)$. Two vertices $x,y$ are adjacent in $Q_{m+n}$ if and only if they differ in exactly one coordinate. If that coordinate lies among the first $m$, then $x''=y''$ and $x',y'$ differ in exactly one coordinate, i.e., $x'y'\in E(Q_m)$; if it lies among the last $n$, then $x'=y'$ and $x''y''\in E(Q_n)$. These are precisely the adjacencies of $Q_m\mathbin{\square}Q_n$, so the map is an isomorphism. The second claim follows by induction, since the Cartesian product is associative up to isomorphism.
\end{proof}

By Lemma~\ref{lem:cube}, we have $Q_{m+n}\cong Q_m\mathbin{\square}Q_n$. Hence, by letting $G=Q_m$ and $H=Q_n$ in Theorem~\ref{thm:prod}, we get the following corollary on subadditivity of altitude on hypercubes.

\begin{corollary}\label{cor:sum}
    $f(Q_{m+n})\le f(Q_m)+f(Q_n)$ for all $m,n\ge 0$.
\end{corollary}

Finally, we have everything necessary to prove Theorem~\ref{thm:altBound}.

\begin{proof}[Proof of Theorem~\ref{thm:altBound}]
    Write $d=4k+r$ with $k=\lfloor d/4\rfloor$ and $0\le r\le 3$. By Lemma~\ref{lem:cube}, $Q_d\cong Q_4\mathbin{\square}\cdots\mathbin{\square}Q_4\mathbin{\square}Q_r$ with $k$ copies of $Q_4$ (if $r=0$, the factor $Q_r$ is omitted). Applying Corollary~\ref{cor:sum} repeatedly, and using $f(Q_4)=3$ from Theorem~\ref{thm:main}(b) and $f(Q_r)=r$ for $r\le3$ from Theorem~\ref{thm:main}(a), we get
    \[
        f(Q_d)\le \underbrace{f(Q_4)+\cdots+f(Q_4)}_{k}+f(Q_r)=3k+r.
    \]
    A direct check gives $\lceil \tfrac{3r}{4}\rceil=r$ for $r\in\{0,1,2,3\}$ (the values are $0,1,2,3$). Since $3k$ is an integer,
    \[
        \Bigl\lceil \tfrac{3d}{4}\Bigr\rceil=\Bigl\lceil 3k+\tfrac{3r}{4}\Bigr\rceil=3k+\Bigl\lceil \tfrac{3r}{4}\Bigr\rceil=3k+r,
    \]
    which proves $f(Q_d)\le\lceil \tfrac{3d}{4}\rceil$. For the last claim, $f(Q_5)\le f(Q_4)+f(Q_1)=3+1=4$ by Corollary~\ref{cor:sum}, and $f(Q_5)\ge4$ by Lemma~\ref{lem:lowfour}.
\end{proof}

\begin{remark}\label{rem:base}
    The method gives a linear gap from any single dimension: if $f(Q_m) \le m-s$ for some $m$, then $f(Q_d)\le (1-\tfrac{s}{m})d+O(1)$. The base case $m=4$, $s=1$ yields the slope $\tfrac{3}{4}$; a base case with a larger ratio $\tfrac{s}{m}$ would improve it.
\end{remark}

\section{Computer verification}\label{sec:comp}

The proofs in this paper do not depend on the computations described here; they serve as consistency checks for the ordering of Theorem~\ref{thm:q4}.

The following checks were carried out for the ordering $O(A,B,\prec)$ of the theorem, with ties inside a class broken by the smaller endpoint. We used two independently written programs: a dynamic program over states (visited set, last vertex, last label) and a depth-first enumeration of simple paths. Both return the same counts of increasing paths, shown in Table~\ref{tab:count}; the script in Appendix~\ref{app:code} contains both programs and reproduces these counts.

\begin{table}[!ht]
    \centering\small
    \begin{tabular}{ccc}
        \toprule
        Graph & Length & Number of increasing paths \\
        \midrule
        $Q_4$ & $3$ & $64$ \\
        $Q_4$ & $4$ & $0$ \\
        \bottomrule
    \end{tabular}
    \caption{Numbers of increasing paths in the ordering of Theorem~\ref{thm:q4}, each path counted once in its increasing direction.}
    \label{tab:count}
\end{table}

As an additional consistency check of Theorem~\ref{thm:prod}, we built from the $Q_4$ ordering the product ordering of $Q_8\cong Q_4\mathbin{\square}Q_4$ described in Section~\ref{sec:prod}. It has $4096=64\cdot 64$ increasing paths with six edges and none with seven edges, in agreement with $f(Q_8)\le 6$. The function \texttt{product} in Appendix~\ref{app:code} constructs this ordering.

\section{Concluding remarks and future scope}\label{sec:concl}

We have shown that $f(Q_d)=d$ if and only if $d\le 3$, that $f(Q_4)=3$ and $f(Q_5)=4$, and that $f(Q_d)\le\lceil \tfrac{3d}{4}\rceil$ for all $d$. Hence the conjecture $f(Q_d)=d$ fails for every $d\ge4$, and the bound $f(G)\le\chi'(G)$ is not tight for hypercubes of dimension at least $4$. For complete graphs a gap of this kind has long been known~\cite{CCS84,GK73}; for sparse regular graphs we are not aware of an earlier linear gap. The following questions seem natural.

\begin{enumerate}[nolistsep]
    \item \emph{Order of growth:} For $d\ge5$, we currently know $\max\{4,\lceil \tfrac{d}{\log d}\rceil\}\le f(Q_d)\le\lceil \tfrac{3d}{4}\rceil$ (binary logarithm). Is $f(Q_d)=\Theta(d)$ or $o(d)$? Even improving the constant $\tfrac34$ would be of interest.
    \item \emph{Exact small values:} Theorem~\ref{thm:altBound} and Lemma~\ref{lem:lowfour} give $f(Q_6)\in\{4,5\}$ and $4\le f(Q_7)\le 6$, and Theorem~\ref{thm:prod} gives $f(Q_8)\le 6$. The pattern $f(Q_d)=d-1$ of $d=4,5$ therefore cannot persist beyond $d=7$. Determining $f(Q_6)$ and $f(Q_7)$, for instance with a SAT solver or an exhaustive search exploiting the symmetry of the hypercube, would show whether it persists at $d=6,7$.
    \item \emph{Better base cases:} As in Remark~\ref{rem:base}, a dimension $m$ with $f(Q_m)\le m-s$ and $\tfrac{s}{m}>\tfrac14$ would lower the slope $\tfrac34$ in the upper bound. For example, $f(Q_6)=4$ or $f(Q_7)\le5$ would do so.
    \item \emph{Products in general:} The inequality of Theorem~\ref{thm:prod} can be strict: $f(Q_4)=3<4=f(Q_2)+f(Q_2)$. When does equality hold, and can the construction be improved by interleaving the two orderings instead of ranking all $G$-edges below all $H$-edges? Equality does hold in small cases, for example, $f(Q_2)=f(Q_1)+f(Q_1)$ and $f(Q_3)=f(Q_2)+f(Q_1)$.
\end{enumerate}

\section*{Acknowledgements}

The author thanks Yeshwanth Pandit and Suresh M. Hegde for introducing the problem, and Jesper Jansson, David Avis, and Leszek A. Gąsieniec for their insightful discussions on the conjecture.

\paragraph{AI disclosure:}
During this work, the author used GPT-6.2 Sol (OpenAI) to write code for computer verification, draft the TikZ code for the figures, and improve the manuscript's proofs and wording. The author reviewed and edited all AI-assisted content, independently checked every computation, and assumes full responsibility for the content of the paper.

\bibliographystyle{SK}
\bibliography{Hypercube_Altitude}

\appendix

\section{Explicit ordering of \texorpdfstring{$\bm{Q_4}$}{Q4}}\label{app:edges}
Identify a vertex $x=(x_1,\dots,x_4)$ with the integer $\sum_i x_i2^{i-1}$. Table~\ref{tab:edges} lists the $32$ edges of $Q_4$ in increasing order of their labels in the ordering of Theorem~\ref{thm:q4}, with ties inside a class broken by the smaller endpoint.

\begin{table}[!ht]
    \centering\small
    \begin{tabular}{rcrcrcrc}
        \toprule
        \# & edge & \# & edge & \# & edge & \# & edge \\
        \midrule
        1 & (0,4) & 9 & (1,3) & 17 & (0,1) & 25 & (0,2) \\
        2 & (1,5) & 10 & (4,6) & 18 & (4,5) & 26 & (5,7) \\
        3 & (10,14) & 11 & (9,11) & 19 & (10,11) & 27 & (8,10) \\
        4 & (11,15) & 12 & (12,14) & 20 & (14,15) & 28 & (13,15) \\
        5 & (2,3) & 13 & (0,8) & 21 & (2,6) & 29 & (1,9) \\
        6 & (6,7) & 14 & (2,10) & 22 & (3,7) & 30 & (3,11) \\
        7 & (8,9) & 15 & (5,13) & 23 & (8,12) & 31 & (4,12) \\
        8 & (12,13) & 16 & (7,15) & 24 & (9,13) & 32 & (6,14) \\
        \bottomrule
    \end{tabular}
    \caption{The ordering of $E(Q_4)$: position and endpoints $(u,v)$ with $u<v$, where vertices are the integers $\sum_i x_i2^{i-1}$.}
    \label{tab:edges}
\end{table}

\section{Verification script}\label{app:code}
The following Python script rebuilds the ordering $O(A,B,\prec)$ of Theorem~\ref{thm:q4} (edges are numbered $0,\dots,31$ here, versus $1,\dots,32$ in the paper), counts its increasing paths in two independent ways, by a dynamic program over (visited set, last vertex, last label) and by depth-first enumeration, and builds the product ordering of $Q_8\cong Q_4\mathbin{\square}Q_4$ used in Section~\ref{sec:comp}. The printed numbers are those of Table~\ref{tab:count} and of the $Q_8$ check.

\begin{verbatim}
def build(d, A, classes):
    B = [i for i in range(1, d + 1) if i not in A]
    rank = {c: k for k, c in enumerate(classes)}
    def cls(x, i):
        bit = lambda j: (x >> (j - 1)) & 1
        if i in A:
            return (i, sum(bit(j) for j in B) % 2)
        return (i, sum(bit(j) for j in A) % 2)
    edges = [(x, x | 1 << (i - 1), rank[cls(x, i)])
            for x in range(1 << d) for i in range(1, d + 1)
            if not (x >> (i - 1)) & 1]
    edges.sort(key=lambda e: (e[2], e[0]))
    return {(x, y): k for k, (x, y, _) in enumerate(edges)}

def count_dp(d, R, L):
    """Increasing paths with L edges: DP over (visited, last vertex, last label)."""
    f = lambda u, v: R[(min(u, v), max(u, v))]
    total = 0
    for s in range(1 << d):
        states = {(1 << s, s, -1)}
        for _ in range(L):
            states = {(m | 1 << w, w, f(u, w))
                for m, u, l in states
                for w in (u ^ (1 << i) for i in range(d))
                if not (m >> w) & 1 and f(u, w) > l}
        total += len(states)
    return total

def count_dfs(d, R, L):
    """Increasing paths with L edges: depth-first enumeration."""
    f = lambda u, v: R[(min(u, v), max(u, v))]
    def go(u, last, seen, k):
        if k == L:
            return 1
        return sum(go(w, f(u, w), seen | 1 << w, k + 1)
                for w in (u ^ 1 << i for i in range(d))
                if not (seen >> w) & 1 and f(u, w) > last)
    return sum(go(s, -1, 1 << s, 0) for s in range(1 << d))

def product(R, d):
    order = sorted(R, key=R.get)
    P, k = {}, 0
    for h in range(1 << d):             # G-edges first, one copy per vertex of H
        for x, y in order:
            P[(x | h << d, y | h << d)] = k; k += 1
    for x, y in order:                  # then, for each edge of H in order,
        for g in range(1 << d):         # its copies, one per vertex of G
            P[(g | x << d, g | y << d)] = k; k += 1
    return P

Q4 = [(3,0),(1,1),(2,1),(4,0),(1,0),(3,1),(2,0),(4,1)]
R4 = build(4, {1, 3}, Q4)
for counter in (count_dp, count_dfs):
    print([counter(4, R4, L) for L in (3, 4)])   # [64, 0] twice
R8 = product(R4, 4)
print([count_dfs(8, R8, L) for L in (6, 7)])   # [4096, 0]
\end{verbatim}

\end{document}